\documentclass[11pt, a4paper]{article}
\usepackage{setspace}
\usepackage{parskip}   % no indent, half-a-line gap between paragraphs (load after \setstretch)

\usepackage[T1]{fontenc}
\usepackage{amssymb}
\usepackage{mathpazo}   % Palatino
\usepackage{microtype}
\usepackage{tikz}
\usepackage{mathtools}
\usepackage{amsthm}
\usepackage[margin=2.5cm]{geometry}
\usepackage{enumitem}
\usepackage[
  colorlinks=true,
  linkcolor=blue!70!black,
  citecolor=green!70!black,
  urlcolor=blue!70!black,
  pdftitle={Counterexamples to the 3/7-conjecture for the isolation game},
  pdfauthor={Brian Hearn, Pedram Noohi, Cameron Strachan}
]{hyperref}
\usepackage{tabularx}
\usepackage{multirow}

\usepackage[
  backend=biber,
  style=numeric,          % labels like [1], [2]
  giveninits=true,
  maxbibnames=99,
  sorting=nyt,            % bibliography in alphabetical order of authors
  sortcites,
  doi=false
]{biblatex}

\renewbibmacro{in:}{\ifentrytype{article}{}
    {\printtext{\bibstring{in}\intitlepunct}}}

\DeclareFieldFormat[article]{pages}{#1}

\renewbibmacro*{title}{%
  \ifboolexpr{ test {\iffieldundef{title}} }
    {}
    {\iffieldundef{doi}
       {\printfield[title]{title}}
       {\printtext[title]{\href{https://doi.org/\thefield{doi}}{\thefield{title}}}}%
     \newunit}}

\newcommand{\ord}[1]{\lvert #1 \rvert}

\newtheorem{theorem}{Theorem}[section]
\newtheorem{lemma}[theorem]{Lemma}
\newtheorem{question}[theorem]{Question}
\newtheorem{observation}[theorem]{Observation}
\newtheorem{conjecture}[theorem]{Conjecture}
\newtheorem{proposition}[theorem]{Proposition}

\title{Counterexamples to the $3/7$-conjecture for the isolation game}
\author{Brian Hearn\thanks{Department of Mathematics, London School of Economics \& Political Science, Houghton Street, London WC2A 2AE, UK
    (\href{mailto:b.hearn@lse.ac.uk}{\textsf{b.hearn@lse.ac.uk}},
    \href{mailto:p.noohi@lse.ac.uk}{\textsf{p.noohi@lse.ac.uk}},
    \href{mailto:c.r.strachan@lse.ac.uk}{\textsf{c.r.strachan@lse.ac.uk}}).}
  \and Pedram Noohi\footnotemark[2]
  \and Cameron Strachan\footnotemark[2]}
\AtBeginDocument{\setcounter{footnote}{1}}

\begin{document}

\maketitle

\begin{abstract}
In the isolation game on a graph $G$, two players, Dominator and Staller, alternately select vertices of $G$.
Each selected vertex must be adjacent to a non-isolated vertex in $G-N[S]$, where $S$ is the set of vertices selected so far.
The game ends when $G-N[S]$ has no edges.
Dominator wishes to minimise the number of moves, and Staller wishes to maximise the number of moves.

Bre\v{s}ar, Dravec, Johnston, Kuenzel, and Rall conjectured that on every graph $G$ with $n$ vertices and no $K_2$ components, the game lasts at most $\lceil 3n/7\rceil$ moves under optimal play, whoever starts.
Bujt\'as, Dravec, Henning, and Klav\v{z}ar conjectured that on every tree~$T$ with~$n\ge3$ vertices, the game lasts at most $3n/7$ moves if Dominator starts.
We disprove both conjectures.
We show that for infinitely many $n$, there exists a tree $T$ on $n$ vertices such that the game on $T$ lasts at least $10n/23$ moves under optimal play, whoever starts, and that for infinitely many $n$, there exists a forest $F$ on $n$ vertices, with no $K_2$ components, such that the game on $F$ lasts at least $27n/62$ moves under optimal play, whoever starts.
\end{abstract}

\section{Introduction}\label{sec:intro}

Let $G$ be a graph.
A set $S\subseteq V(G)$ is \textit{isolating} if $G-N[S]$ has no edges, where $N[S]$ is the set of vertices which are in $S$ or adjacent to a vertex in $S$.
The minimum size of an isolating set is the \textit{isolation number} of $G$, introduced by Caro and Hansberg~\cite{CH17}.
Bre\v{s}ar, Dravec, Johnston, Kuenzel, and Rall~\cite{BDJKR26} introduced the following game version.
In the \textit{isolation game} on~$G$, two players, Dominator and Staller, alternately select vertices of $G$.
If $S$ is the set of vertices selected so far, then a vertex may be selected if and only if it is adjacent to a non-isolated vertex in $G-N[S]$, and the game ends when no such vertex exists, or equivalently when $S$ is an isolating set.
Dominator wishes to end the game as soon as possible, and Staller wishes to prolong the game for as long as possible.
The \textit{Dominator-start game isolation number} $\iota_g(G)$ is the number of moves of the isolation game on $G$ under optimal play when Dominator starts.
The \textit{Staller-start game isolation number}~$\iota_g'(G)$ is the number of moves of the isolation game on $G$ under optimal play when Staller starts.

The isolation game was inspired by the \textit{domination game} of Bre\v{s}ar, Klav\v{z}ar, and Rall~\cite{BKR10}, where Dominator and Staller build a dominating set, i.e.\ a set $S\subseteq V(G)$ such that $N[S]=V(G)$, rather than an isolating set.
Let $\gamma_g(G)$ denote the number of moves of the domination game on $G$, played optimally, with Dominator starting.
Kinnersley et al.~\cite{KWZ13} showed that $\gamma_g(G)=3n/5$ for any graph $G$ on $n$ vertices obtained from another graph $H$ by attaching two paths of length $2$ to each vertex of $H$, and conjectured that $\gamma_g(G)\leq 3n/5$ for every graph $G$ on $n$ vertices with no isolated vertices.
This conjecture was later proved by Versteegen~\cite{V24}.

More recently, Bre\v{s}ar et al.~\cite{BDJKR26} showed that $\lvert\iota_g(G)-\iota_g'(G)\rvert\le1$ for every graph $G$, and that $\iota_g(G)\leq n/2$ for every graph $G$ on $n$ vertices.
This upper bound is attained by the trivial example of $n/2$ disjoint copies of $K_2$.
The central question for the isolation game is to determine how large $\iota_g(G)$ and $\iota'_g(G)$ can be when $G$ has no $K_2$ components.
To this end, Bre\v{s}ar et al.~\cite{BDJKR26} showed that $\iota_g(G)=\iota_g'(G)=3n/7$ for any graph $G$ on $n$ vertices obtained from another graph $H$ by attaching two paths of length $3$ to each vertex of $H$. This motivated their following conjecture, analogous to the aforementioned domination game conjecture of~\cite{KWZ13}.

\begin{conjecture}[{\cite[Conjecture~3.3]{BDJKR26}}]\label{conj:BDJKR}
We have $\iota_g(G),\iota_g'(G)\le\lceil 3n/7\rceil$ for every graph $G$ on $n$ vertices with no $K_2$ components.
\end{conjecture}

Bujt\'as, Dravec, Henning, and Klav\v{z}ar~\cite{BDHK26} proved that $\iota_g(T)\le 5n/11$ for every tree $T$ on $n\ge3$ vertices, and conjectured the following.

\begin{conjecture}[{\cite[Conjecture~5.4]{BDHK26}}]\label{conj:BDHK}
We have $\iota_g(T)\le 3n/7$ for every tree $T$ on $n\ge3$ vertices.
\end{conjecture}

We construct infinite families of counterexamples to Conjectures~\ref{conj:BDJKR} and~\ref{conj:BDHK}.
In particular, we show the following.

\begin{theorem}\label{thm:trees}
    For infinitely many $n$, there exists a tree $T$ on $n$ vertices such that $\iota_g(T),\iota_g'(T)\geq 10n/23$.
\end{theorem}

\begin{theorem}\label{thm:forests}
    For infinitely many $n$, there exists a forest $F$ on $n$ vertices with no $K_2$ components such that $\iota_g(F),\iota_g'(F)\geq 27n/62$.
\end{theorem}

\section{The counterexamples}\label{sect:counterexamples}
 
\begin{figure}[ht]
\centering
\begin{tikzpicture}[scale=0.5,every node/.style={circle,draw,fill,inner sep=1.3pt}]
% T_15
\node[label=above:$c$] (c0) at (0,0) {};
\foreach \r in {-1.1,1.1}{
\draw (c0)--(\r,-0.8) node {};
\draw (\r,-0.8)--(\r-0.25,-1.4) node {} --(\r-0.5,-2) node {} --(\r-0.75,-2.6) node {};
\draw (\r,-0.8)--(\r+0.25,-1.4) node {} --(\r+0.5,-2) node {} --(\r+0.75,-2.6) node {};
}
\path (0,-3.4) node[draw=none,fill=none] {$T_{15}$};
% T_23
\begin{scope}[xshift=7.2cm]
\node[label={[label distance=-1pt,yshift=2pt]left:$c$}] (c) at (0,0) {};
\node[label={[label distance=-1pt]left:$b$}] (b) at (0,1.1) {};
\draw (b)--(c);
\foreach \r in {-2.2,0,2.2}{
\draw (c)--(\r,-0.8) node {};
\draw (\r,-0.8)--(\r-0.25,-1.4) node {} --(\r-0.5,-2) node {} --(\r-0.75,-2.6) node {};
\draw (\r,-0.8)--(\r+0.25,-1.4) node {} --(\r+0.5,-2) node {} --(\r+0.75,-2.6) node {};
}
\path (0,-3.4) node[draw=none,fill=none] {$T_{23}$};
\end{scope}
% T_31
\begin{scope}[xshift=16.6cm]
\node[label={[label distance=-1pt,yshift=2pt]left:$c$}] (c2) at (0,0) {};
\node[label={[label distance=-1pt]left:$b$}] (b2) at (0,1.1) {};
\node[label={[label distance=-1pt]left:$a$}] (a2) at (0,2.2) {};
\draw (a2)--(b2)--(c2);
\foreach \r in {-3.3,-1.1,1.1,3.3}{
\draw (c2)--(\r,-0.8) node {};
\draw (\r,-0.8)--(\r-0.25,-1.4) node {} --(\r-0.5,-2) node {} --(\r-0.75,-2.6) node {};
\draw (\r,-0.8)--(\r+0.25,-1.4) node {} --(\r+0.5,-2) node {} --(\r+0.75,-2.6) node {};
}
\path (0,-3.4) node[draw=none,fill=none] {$T_{31}$};
\end{scope}
\end{tikzpicture}
\caption{The trees $T_{15}$, $T_{23}$, and $T_{31}$.}\label{fig:JR}
\end{figure}
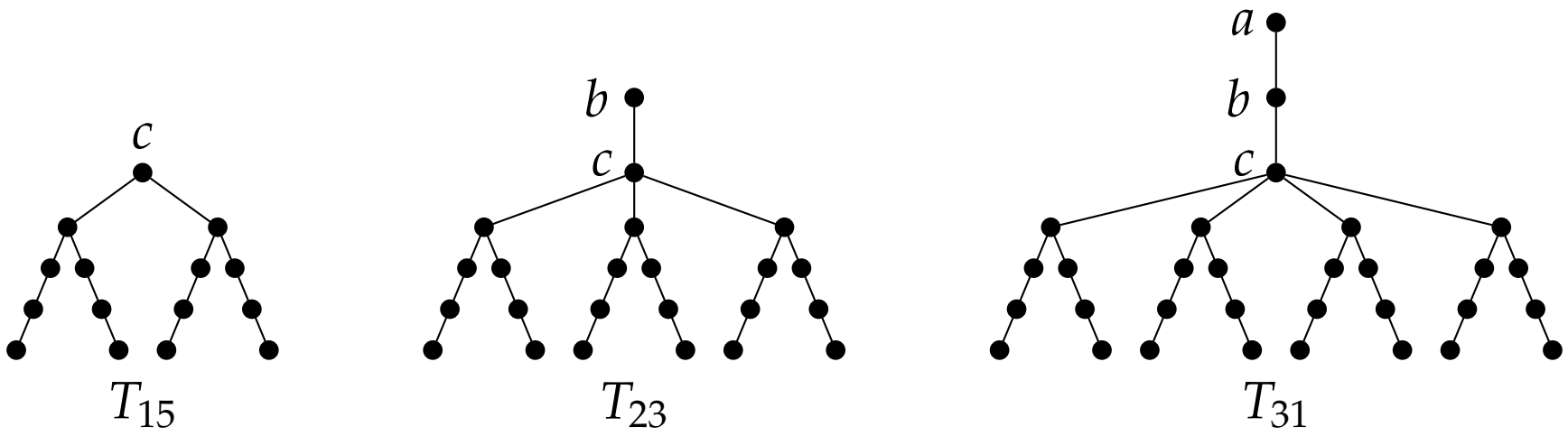

An \textit{arm} is a copy of the path~$P_7$ on~$7$ vertices.
The \textit{centre} of an arm~$A$ is the vertex of $A$ at distance~$3$ from both leaves of~$A$.
The \textit{fingers} of an arm~$A$ are the two copies of~$P_3$ that remain when the centre of~$A$ is deleted.
To \textit{attach} an arm~$A$ to a vertex~$c$ means to add an edge from $c$ to the centre of~$A$.
Let $T_{15}$ be the tree obtained by attaching two arms to a vertex $c$.
Let $T_{23}$ be the tree obtained from an edge $bc$ by attaching three arms to $c$.
Let $T_{31}$ be the tree obtained from a path $abc$ by attaching four arms to $c$.
In each case, we call $c$ the \textit{hub}.
These trees have $15$, $23$, and $31$ vertices, respectively, and are shown in Figure~\ref{fig:JR}.
 
\begin{figure}[h!]
\centering
\begin{tikzpicture}[scale=0.5,every node/.style={circle,draw,fill,inner sep=1.3pt}]
\draw (0,0)--(12.2,0);
\foreach \v/\i in {0/1,6.1/2,12.2/3}{
\begin{scope}[xshift=\v cm]
\node[label={above:$c_{u_{\i}}$}] at (0,0) {};
\foreach \r in {-1.1,1.1}{
\draw (0,0)--(\r,-0.8) node {};
\draw (\r,-0.8)--(\r-0.25,-1.4) node {} --(\r-0.5,-2) node {} --(\r-0.75,-2.6) node {};
\draw (\r,-0.8)--(\r+0.25,-1.4) node {} --(\r+0.5,-2) node {} --(\r+0.75,-2.6) node {};
}
\end{scope}
}
\end{tikzpicture}
\caption{The rooted product $P_3\circ_c T_{15}$.}\label{fig:rooted}
\end{figure}
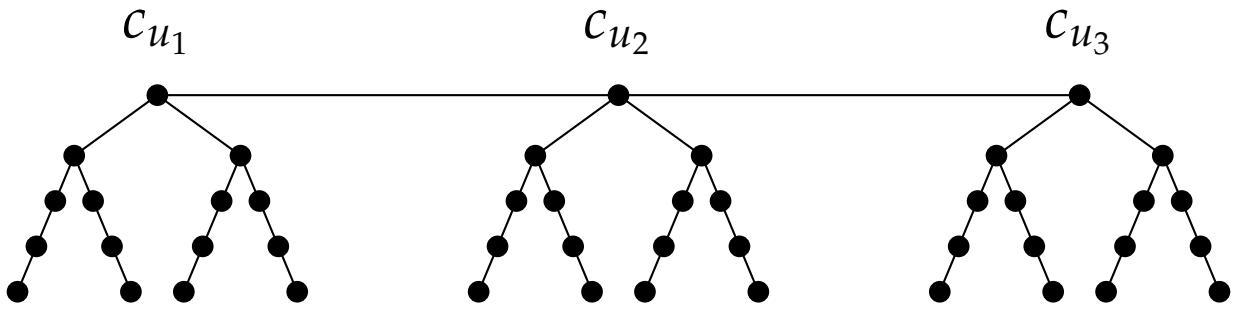

Let $G$ and $H$ be graphs and let $v\in V(H)$.
The \textit{rooted product} $G\circ_v H$, introduced by Godsil and McKay~\cite{GM78}, is defined as follows.
For each $u\in V(G)$, let $H_u$ be a copy of $H$, and let $v_u\in V(H_u)$ denote the copy of $v$ in $H_u$.
Then $G\circ_v H$ is obtained from the disjoint union $\bigsqcup_{u\in V(G)}H_u$ by adding an edge $v_uv_{u'}$ whenever $uu'\in E(G)$.
An example is shown in Figure~\ref{fig:rooted}.

Note that the number of vertices of $G\circ_v H$ is the product of the numbers of vertices of~$G$ and~$H$, and that $G\circ_v H$ is a tree whenever $G$ and $H$ are trees.
In the language of rooted products, the construction of Bre\v{s}ar et al.~\cite{BDJKR26} discussed in the introduction showed that $\iota_g(G\circ_m P_7)=\iota_g'(G\circ_m P_7)=3n/7$ for every graph $G$, where $m$ is the centre of the arm $P_7$ and $n$ is the number of vertices of $G\circ_m P_7$.
Our constructions are as follows.

\begin{proposition}\label{prop:T15}
Let $G$ be a graph, and let $n$ be the number of vertices of $G\circ_c T_{15}$.
Then $\iota_g(G\circ_c T_{15})\ge\lfloor 13n/30\rfloor$ and $\iota_g'(G\circ_c T_{15})\ge\lceil 13n/30\rceil$.
\end{proposition}

\begin{proposition}\label{prop:T23}
Let $G$ be a graph, and let $n$ be the number of vertices of $G\circ_b T_{23}$.
Then $\iota_g(G\circ_b T_{23})\ge 10n/23$ and $\iota_g'(G\circ_b T_{23})\ge 10n/23$.
\end{proposition}

Given a graph $G$ and a natural number $k$, let $kG$ denote the disjoint union of $k$ copies of $G$.

\begin{proposition}\label{prop:T31}
Let $k\geq 1$, and let $n=31k$ be the number of vertices of $kT_{31}$.
Then $\iota_g(kT_{31})\ge\lfloor 27n/62\rfloor$ and $\iota_g'(kT_{31})\ge\lceil 27n/62\rceil$.
\end{proposition}

Theorems~\ref{thm:trees} and~\ref{thm:forests} follow immediately from Propositions~\ref{prop:T23} and~\ref{prop:T31}, respectively.

\begin{proof}[Proof of Theorem~\ref{thm:trees}]
For every tree $T$, apply Proposition~\ref{prop:T23} to the tree $T\circ_b T_{23}$.
\end{proof}

\begin{proof}[Proof of Theorem~\ref{thm:forests}]
For every $k\geq 1$, apply Proposition~\ref{prop:T31} to the forest $2kT_{31}$.
\end{proof}
 
\section{Preliminaries}\label{sec:prelim}

All graphs in this paper are finite and simple.
Given a graph~$G$ and a vertex $v\in V(G)$, we use~$N(v)$ for the set of neighbours of~$v$, and set $N[v]\coloneqq N(v)\cup\{v\}$.
Given a graph $G$ and a subset $S\subseteq V(G)$, let $N[S]\coloneqq\bigcup_{v\in S}N[v]$.
We say a vertex $v$ \textit{dominates} the vertices in $N[v]$.
For each $k\ge1$, $P_k$ denotes the path on $k$ vertices.

It will be helpful to consider the following slight generalisation of the isolation game on a graph~$G$.
Let $G$ be a graph and let $M\subseteq V(G)$.
We define the isolation game on $G\mid M$ as follows.
Dominator and Staller alternately select vertices of $G$.
If $S$ is the set of vertices selected so far, then a vertex may be selected if and only if it is adjacent to a non-isolated vertex in $G-(N[S]\cup M)$, and the game ends when no such vertex exists.
We think of the isolation game on $G\mid M$ as the isolation game on~$G$, but with the vertices in $M$ already dominated before the game begins.
As with the isolation game on $G$, we define $\iota_g(G\mid M)$ and $\iota_g'(G\mid M)$ to be the number of moves of the isolation game on $G\mid M$ under optimal play when Dominator and Staller start, respectively.

The following lemma of Bre\v{s}ar et al.~\cite{BDJKR26} says that starting the isolation game with vertices already dominated cannot lengthen the game.

\begin{lemma}[{Continuation Principle~\cite[Lemma~2.2]{BDJKR26}}]\label{lem:CP}
If $G$ is a graph and $M\subseteq M'\subseteq V(G)$, then $\iota_g(G\mid M')\le\iota_g(G\mid M)$ and $\iota_g'(G\mid M')\le\iota_g'(G\mid M)$.
\end{lemma}

Following Goddard and Henning~\cite{GH26} and Bujt\'as et al.~\cite{BDHK26}, it will be helpful to colour the vertices of $G$ in order to keep track of what moves are legal.
Suppose that $S$ is the set of vertices selected so far in the isolation game on $G\mid M$.
We call the non-isolated vertices of $G-(N[S]\cup M)$ \textit{white}, and all other vertices \textit{marked}.
A marked vertex is \textit{blue} if it has a white neighbour, and \textit{red} otherwise.

By definition, a vertex can be selected on a given turn if and only if it is adjacent to a white vertex.
Therefore, since every white vertex has a white neighbour, a vertex can be selected if and only if it is white or blue, and the game ends when no white vertices remain.
Observe that blue vertices can never become white, and red vertices can never become white or blue.
Moreover, the set of legal moves at every point of the game, and the effect of each legal move on the set of white vertices, depend only on the white vertices and the edges incident with them.
Therefore, since a vertex is red if and only if it is not adjacent to a white vertex, the game is unchanged if we delete all red vertices and all edges between blue vertices.
With this in mind, following Goddard and Henning~\cite{GH26}, we define the \textit{isolation residual graph} $R_{G\mid M}(S)$ to be the subgraph of~$G$ induced by its white and blue vertices, with all edges between blue vertices deleted.
Then, if~$B$ is the set of blue vertices of $R_{G\mid M}(S)$, the remainder of the game on $G\mid M$ is precisely the isolation game on $R_{G\mid M}(S)\mid B$.
In other words, we need only track the isolation residual graph of the game at each point, not the whole of $G$.
For brevity, from now on we will write residual graph instead of isolation residual graph, and given a residual graph $R$ with blue vertices $B$, we will always write $R$ instead of $R\mid B$, and write $R\mid X$ instead of $R\mid(B\cup X)$ for each $X\subseteq V(R)$.

Given a residual graph $R$, \textit{marking} a set $X\subseteq V(R)$ means replacing the game on $R$ with the game on $R\mid X$, which by the above discussion is the game on a new residual graph $R'$.
We conclude this section by recording the following consequence of Lemma~\ref{lem:CP}.

\begin{observation}\label{obs:marking}\leavevmode
\begin{enumerate}[label=(\roman*), ref=\thetheorem(\roman*)]
    \item\label{obs:marking-i} Marking additional vertices at any point of the game cannot lengthen the rest of the game.
    \item\label{obs:marking-ii} Suppose that Dominator can select either $u$ or $v$, and that every vertex which would become marked if Dominator selected $u$ would also become marked if Dominator selected $v$.
    Then, for the purposes of finding lower bounds on $\iota_g$ and $\iota_g'$, we may assume that Dominator never selects $u$.
\end{enumerate}
\end{observation}

Observation~\ref{obs:marking-i} is immediate from Lemma~\ref{lem:CP} since it suffices to keep track of the residual graph of the game at each point.
Observation~\ref{obs:marking-ii} follows since selecting $v$ instead of $u$ would only mark additional vertices, which cannot lengthen the game by Observation~\ref{obs:marking-i}.

\section{Proof of Propositions~\ref{prop:T15}, \ref{prop:T23}, and~\ref{prop:T31}}

In this section, we prove Propositions~\ref{prop:T15}, \ref{prop:T23}, and~\ref{prop:T31}.
An outline of our proof is as follows.
First, we define a collection $\mathcal{R}$ of connected residual graphs, assign a weight to each of them, and extend these weights additively to disjoint unions.
We then prove Lemma~\ref{lem:weight}, which says that on any disjoint union $R$ of residual graphs from $\mathcal{R}$, Staller can ensure that the game lasts at least the weight of $R$, rounded down if Dominator starts and rounded up if Staller starts.
We prove Lemma~\ref{lem:weight} by defining a strategy for Staller which ensures that every move of Dominator, together with Staller's next move, decreases the floor of the current weight by at most $2$.
Finally, we deduce Propositions~\ref{prop:T15}, \ref{prop:T23}, and~\ref{prop:T31} from Lemma~\ref{lem:weight} by marking suitable vertices at the start of the game (which cannot lengthen the game by Lemma~\ref{lem:CP}) so that the resulting residual graph is a disjoint union of residual graphs from $\mathcal{R}$.

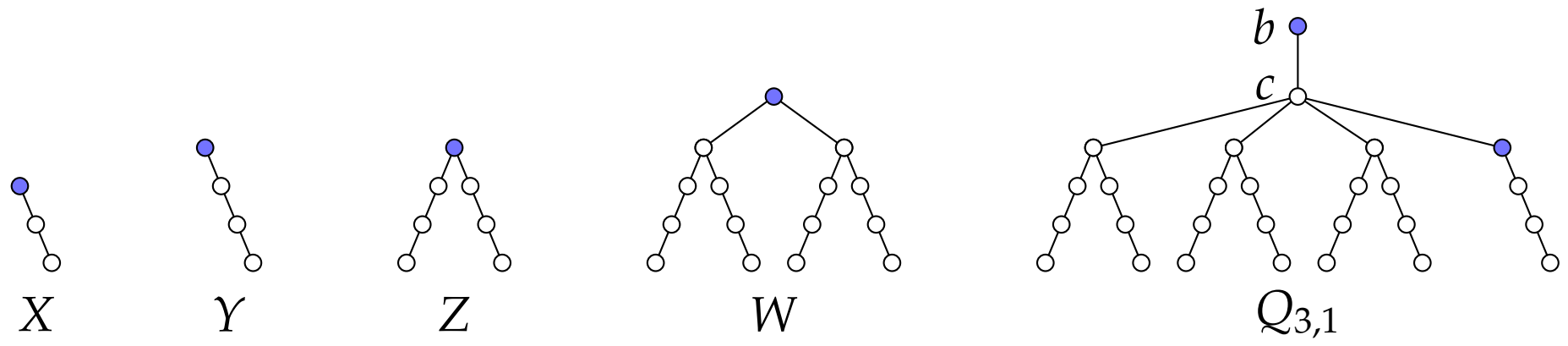
\begin{figure}[!ht]
\centering
\begin{tikzpicture}[scale=0.5,
  wv/.style={circle,draw,fill=white,inner sep=1.3pt},
  bv/.style={circle,draw,fill=blue!55,inner sep=1.3pt}]
\draw (0,-0.8)--(0.5,-2);
\node[bv] at (0,-0.8) {}; \node[wv] at (0.25,-1.4) {}; \node[wv] at (0.5,-2) {};
\node at (0.25,-2.8) {$X$};
\draw (2.9,-0.2)--(3.65,-2);
\node[bv] at (2.9,-0.2) {};
\foreach \t in {1,2,3} \node[wv] at (2.9+0.25*\t,-0.2-0.6*\t) {};
\node at (3.275,-2.8) {$Y$};
\draw (6.05,-2)--(6.8,-0.2)--(7.55,-2);
\foreach \t in {1,2,3} {\node[wv] at (6.8-0.25*\t,-0.2-0.6*\t) {}; \node[wv] at (6.8+0.25*\t,-0.2-0.6*\t) {};}
\node[bv] at (6.8,-0.2) {};
\node at (6.8,-2.8) {$Z$};
% W
\foreach \r in {10.7,12.9}{
\draw (11.8,0.6)--(\r,-0.2);
\draw (\r-0.75,-2)--(\r,-0.2)--(\r+0.75,-2);
\foreach \t in {0,1,2,3} {\node[wv] at (\r-0.25*\t,-0.2-0.6*\t) {}; \node[wv] at (\r+0.25*\t,-0.2-0.6*\t) {};}
}
\node[bv] at (11.8,0.6) {};
\node at (11.8,-2.8) {$W$};
\begin{scope}[xshift=15cm,yshift=0.6cm]
\draw (5,1.1)--(5,0);
\foreach \r in {1.8,4,6.2}{
\draw (5,0)--(\r,-0.8);
\draw (\r-0.75,-2.6)--(\r,-0.8)--(\r+0.75,-2.6);
\foreach \t in {0,1,2,3} {\node[wv] at (\r-0.25*\t,-0.8-0.6*\t) {}; \node[wv] at (\r+0.25*\t,-0.8-0.6*\t) {};}
}
\draw (5,0)--(8.2,-0.8)--(8.95,-2.6);
\foreach \t in {1,2,3} \node[wv] at (8.2+0.25*\t,-0.8-0.6*\t) {};
\node[bv] at (8.2,-0.8) {};
\node[wv,label={[label distance=-1pt,yshift=2pt]left:$c$}] at (5,0) {};
\node[bv,label={[label distance=-1pt]left:$b$}] at (5,1.1) {};
\node at (5,-3.4) {$Q_{3,1}$};
\end{scope}
\end{tikzpicture}
\caption{The residual graphs $X,Y,Z,W,Q_{3,1}\in\mathcal{R}$.}\label{fig:comps}
\end{figure}

Let $R$ be a residual graph and let $c$ be a vertex of $R$.
An \textit{intact arm} attached to $c$ is an arm whose seven vertices are white and whose centre is adjacent to $c$.
A \textit{cut arm} attached to $c$ is a copy of $P_4$ whose end-vertex adjacent to $c$ is blue and whose other three vertices are white, and we call the blue vertex its \textit{centre} and the rest its \textit{finger}.
A \textit{hub} is a vertex to which at least one intact or cut arm is attached.
We write $m$ for the centre of an arm and $x$, $y$, $z$ for the vertices of a finger, in order from the centre.
For residual graphs $R$ and $R'$, we write $R+R'$ for their disjoint union, and, as in Section~\ref{sect:counterexamples}, $kR$ for the disjoint union of $k$ copies of $R$, where $0R$ is the empty graph.
Let~$\mathcal{R}$ be the collection consisting of the following residual graphs.
(We illustrate some of these in Figure~\ref{fig:comps}.)
\begin{itemize}
    \item $X$: a copy of $P_3$ with a blue end-vertex and all other vertices white.
    \item $Y$: a copy of $P_4$ with a blue end-vertex and all other vertices white.
    \item $Z$: a copy of $P_7$ with a blue centre and all other vertices white.
    \item $W_j$ for each $j\geq 2$: a blue hub with $j$ intact arms attached.
    We let $W\coloneqq W_2$.
    \item $Q_{k,d}$ for each $k\ge3$ and $d\ge0$: an edge $bc$ with $b$ blue, $c$ white, and with $k$ intact arms and $d$ cut arms attached to $c$.
    \item $T_{31}$: the tree defined in Section~\ref{sect:counterexamples}, with every vertex white.
\end{itemize}

As discussed at the start of this section, we now assign a weight $\omega(R)$ to each $R\in\mathcal{R}$.
These can be found in Table~\ref{tab:weights}.
We then extend $\omega$ additively to disjoint unions.

\begin{table}[!ht]
\centering
\renewcommand{\arraystretch}{1.3}
\setlength{\tabcolsep}{10pt}
\begin{tabular}{|c|c|c|c|c|c|c|}
\hline
\textbf{Residual graph} & $X$ & $Y$ & $Z$ & $W_j$ & $Q_{k,d}$ & $T_{31}$\\
\hline\hline
\textbf{Weight} & $1$ & $3/2$ & $3$ & $3j+1/2$ & $3k+3d/2+1$ & $27/2$\\
\hline
\end{tabular}
\caption{The weights $\omega(R)$ of the residual graphs $R\in \mathcal{R}$.}\label{tab:weights}
\end{table}

\begin{lemma}\label{lem:weight}
Let $R$ be a disjoint union of residual graphs from $\mathcal{R}$.
Then $\iota_g(R)\ge\lfloor\omega(R)\rfloor$ and ${\iota_g'(R)\ge\lceil\omega(R)\rceil}$.
\end{lemma}

\begin{proof}
We prove both bounds simultaneously by strong induction on the number of white vertices.
If there are no white vertices, then the game ends immediately and both bounds are~$0$.
We now assume that $R$ has at least one white vertex and that both bounds hold for every disjoint union of members of $\mathcal{R}$ with fewer white vertices than $R$.
Since every legal move strictly decreases the number of white vertices, whenever a non-empty sequence of moves leaves a disjoint union of members of~$\mathcal{R}$, we may apply the induction hypothesis to the resulting residual graph.

Suppose $R$ has a component $W_j$ with $j\ge3$.
Then marking the centres of $j-2$ of its arms turns it into $W+(j-2)Z$, since the edges from the hub to these centres now join two blue vertices.
This reduces the number of white vertices without changing the weight, because $\omega(W_j)=\omega(W)+(j-2)\omega(Z)$.
So the bounds for $R$ follow from Observation~\ref{obs:marking-i} and induction.
Therefore, we may assume that $R$ has no component $W_j$ with $j\ge3$.

We now show that $\iota_g'(R)\geq \lceil \omega(R)\rceil$.
By induction, it suffices to show that Staller has a move which leaves a disjoint union $R'$ of members of $\mathcal{R}$ with $\lfloor\omega(R')\rfloor\ge\lceil\omega(R)\rceil-1$.
If $R$ has a component isomorphic to $T_{31}$, $Q_{k,d}$, $W$, or $Y$, then let Staller select, in that component, $a$, $b$, the hub, or the blue vertex, respectively, which leaves $Q_{4,0}$, $W_k+dY$, $2Z$, or $X$.
(Selecting $b$ in $Q_{k,d}$ marks $c$, so each cut arm becomes a copy of~$Y$.)
By Table~\ref{tab:weights}, this lowers the weight by $1/2$.
Therefore, since $\omega(R)\in\frac{1}{2}\mathbb{Z}$, by induction we have $\iota_g'(R)\ge1+\lfloor \omega(R)-1/2\rfloor=\lceil \omega(R)\rceil$ in this case.
If $R$ has no component isomorphic to~$T_{31}$, $Q_{k,d}$, $W$, or $Y$, then every component of $R$ is a copy of $X$ or $Z$, so $\omega(R)$ is an integer.
In this case, let Staller select a vertex of a copy of $X$, or the centre of a copy of $Z$ (which leaves $2X$).
Either move lowers the weight by $1$, so by induction we have $\iota_g'(R)\ge1+(\omega(R)-1)=\lceil \omega(R)\rceil$.

We now show that $\iota_g(R)\ge\lfloor\omega(R)\rfloor$.
By induction, it suffices to show that for every move of Dominator, either Staller has a reply which leaves a disjoint union $R''$ of members of $\mathcal{R}$ with $\lfloor\omega(R'')\rfloor\ge\lfloor\omega(R)\rfloor-2$, or Dominator's move leaves a disjoint union $R'$ of members of $\mathcal{R}$ with $\lceil\omega(R')\rceil\ge\lfloor\omega(R)\rfloor-1$, in each case possibly after marking some further vertices, which is allowed by Observation~\ref{obs:marking-i}.

If Dominator selects $x$ on an intact arm, then $m$, $x$, $y$, and $z$ become marked (observe that $z$ no longer has a white neighbour in this case).
Therefore, selecting $x$ marks every vertex that would be marked by selecting either $y$ or $z$ on the same finger.
Similarly, selecting $c$ marks every vertex that would be marked by selecting $a$ or $b$ in $T_{31}$, or $b$ in $Q_{k,d}$.
Therefore, by Observation~\ref{obs:marking-ii}, we may assume that Dominator never selects $y$ or $z$ on an intact arm, $a$ or $b$ in $T_{31}$, or $b$ in $Q_{k,d}$.
We conclude that, up to symmetry, Dominator's move is always one of the moves described in Table~\ref{tab:rows}.
Table~\ref{tab:rows} should be read as follows.
In each row, the first two columns give a component~$C$ and a move that Dominator can make in~$C$.
If the third column is blank, then the last two columns give the residual graph that replaces $C$ after Dominator's move, and the loss in weight after Dominator's move (for both, possibly after marking some further vertices).
Otherwise, the third column gives Staller's reply in $C$, and the last two columns give the residual graph that replaces $C$ after both moves, and the total loss in weight after both moves.

\begin{table}[!ht]
\centering
\renewcommand{\arraystretch}{1.3}
\setlength{\tabcolsep}{10pt}
\begin{tabularx}{\textwidth}{
    |@{\hspace{5pt}}c@{\hspace{5pt}}
    |>{\centering\arraybackslash}X
    |c|c|c|}
\hline
\textbf{Component} & \textbf{Dominator} & \textbf{Staller}
    & \textbf{Result} & \textbf{Loss}\\
\hline\hline

$X$ & any vertex & & $\emptyset$ & $1$\\
\hline

\multirow{2}{*}{$Y$}
    & the blue vertex & & $X$ & $1/2$\\
\cline{2-5}
    & a white vertex & & $\emptyset$ & $3/2$\\
\hline

\multirow{2}{*}{$Z$}
    & the centre & & $2X$ & $1$\\
\cline{2-5}
    & a white vertex & & $Y$ & $3/2$\\
\hline

\multirow{3}{*}{$W$}
    & the hub & & $2Z$ & $1/2$\\
\cline{2-5}
    & the centre of an arm & the hub & $Z+2X$ & $3/2$\\
\cline{2-5}
    & $x$ & the hub & $Z+Y$ & $2$\\
\hline

\multirow{5}{*}{$Q_{k,d}$}
    & $c$ & & $kZ+dY$ & $1$\\
\cline{2-5}
    & the centre of an intact arm & & $W_{k-1}+dY+2X$ & $3/2$\\
\cline{2-5}
    & $x$ on an intact arm & $b$ & $W_{k-1}+(d+1)Y$ & $2$\\
\cline{2-5}
    & the centre of a cut arm & & $W_k+(d-1)Y+X$ & $1$\\
\cline{2-5}
    & a white vertex of a cut arm & $b$ & $W_k+(d-1)Y$ & $2$\\
\hline

\multirow{3}{*}{$T_{31}$}
    & $c$ & & $4Z$ & $3/2$\\
\cline{2-5}
    & the centre of an arm & & $3Z+3X$ & $3/2$\\
\cline{2-5}
    & $x$ & $a$ & $Q_{3,1}$ & $2$\\
\hline

\end{tabularx}
\caption{Dominator's moves in the proof of Lemma~\ref{lem:weight},
up to symmetry.}
\label{tab:rows}
\end{table}

The values in Table~\ref{tab:rows} are routine to check, but we will explain the less obvious ones.
Selecting the centre of an intact arm marks the first vertex of each of its fingers, leaving two copies of $X$, and marks the hub.
Selecting $x$ on an intact arm removes the corresponding
finger and turns its centre blue.
If the hub is white, this leaves a cut arm attached to the
hub, while if the hub is blue, this leaves a separate copy
of $Y$.
Whenever the hub becomes marked, every cut arm whose finger
is unaffected by the move becomes a separate copy of $Y$.
Selecting the centre of a cut arm leaves a copy of $X$
on that arm.
Staller's replies are all legal, since the hub of $W$ still has a white neighbour, since the hub $c$ of $Q_{k,d}$ is still white, and since in $T_{31}$, the vertex $a$ is still white (Staller's reply at $a$ in $T_{31}$ makes $b$ a blue leaf of the white hub $c$, giving $Q_{3,1}$).
Finally, after Dominator selects the centre of an arm of $T_{31}$, we use Observation~\ref{obs:marking-i} to mark the centres of the other three arms, which leaves $3Z$, two copies of $X$ from the selected arm, and a copy of $X$ formed by~$c$,~$b$, and~$a$.

If the table prescribes a reply for Staller, then Dominator's move and Staller's reply together lower the weight by at most $2$, so by induction the game lasts at least $2+\lfloor \omega(R)-2\rfloor=\lfloor \omega(R)\rfloor$ moves.
Otherwise, after Dominator's move (and any marking described above), Staller is to move on a disjoint union $R'$ of residual graphs from $\mathcal{R}$ with $\omega(R')\ge\omega(R)-3/2$, so by induction the game lasts at least $1+\lceil \omega(R')\rceil$ moves.
Since $\lfloor \omega(R)\rfloor-\lceil \omega(R')\rceil\le \omega(R)-\omega(R')\le3/2$, and the left-hand side is an integer, this is at least $\lfloor \omega(R)\rfloor$.
Therefore we have ${\iota_g(R)\ge\lfloor\omega(R)\rfloor}$.
\end{proof}

We now complete the proofs of Propositions~\ref{prop:T15},~\ref{prop:T23}, and~\ref{prop:T31}.

\begin{proof}[Proof of Proposition~\ref{prop:T15}]
Let $G$ be a graph on $\ell$ vertices.
Let $G'\coloneqq G\circ_c T_{15}$, which has $n=15\ell$ vertices.
Let $M\coloneqq\{c_u:u\in V(G)\}$.
By Lemma~\ref{lem:CP}, it suffices to bound $\iota_g(G'\mid M)$ and $\iota_g'(G'\mid M)$ from below.
The residual graph at the start of the game on $G'\mid M$ is the disjoint union $\ell W$, which has weight $13\ell/2=13n/30$.
The proposition then follows from Lemma~\ref{lem:weight}.
\end{proof}

\begin{proof}[Proof of Proposition~\ref{prop:T23}]
Let $G$ be a graph on $\ell$ vertices.
Let $G'\coloneqq G\circ_b T_{23}$, which has $n=23\ell$ vertices.
Let $M\coloneqq\{b_u:u\in V(G)\}$.
By Lemma~\ref{lem:CP}, it suffices to bound $\iota_g(G'\mid M)$ and $\iota_g'(G'\mid M)$ from below.
The residual graph at the start of the game on $G'\mid M$ is the disjoint union $\ell Q_{3,0}$, which has weight $10\ell=10n/23$.
The proposition then follows from Lemma~\ref{lem:weight}.
\end{proof}
 
\begin{proof}[Proof of Proposition~\ref{prop:T31}]
Since $n=31k$, the residual graph $kT_{31}$ has weight $27k/2=27n/62$, and so the proposition follows immediately from Lemma~\ref{lem:weight}.
\end{proof}

\section{Further directions}\label{sec:further}

Bre\v{s}ar et al.~\cite{BDJKR26} showed that $\iota_g(G)\leq n/2$ for every graph $G$ on $n$ vertices, and noted that this bound is attained by $C_6$.
Bujt\'as et al.~\cite{BDHK26} showed that $\iota_g(T)\leq 5n/11$ for every tree $T$ on $n\geq3$ vertices.
Since Conjectures~\ref{conj:BDJKR} and~\ref{conj:BDHK} are false, the most natural question is as follows: how much can the constants in front of~$n$ in the above inequalities be improved (ignoring small graphs)?
Let $\mathcal{G}$ denote the set of graphs with no $K_2$ components.
Let $\mathcal{T}$ denote the set of trees.
Let
\begin{align*}
m&\coloneqq\inf\{\alpha:\iota_g(G)\le\alpha\ord{V(G)}\text{ for every sufficiently large }G\in\mathcal{G}\},\\
t&\coloneqq\inf\{\alpha:\iota_g(T)\le\alpha\ord{V(T)}\text{ for every sufficiently large }T\in\mathcal{T}\}.
\end{align*}
We know from the results of~\cite{BDJKR26} and~\cite{BDHK26} discussed above, and from Theorems~\ref{thm:trees} and~\ref{thm:forests}, that $27/62\leq m\leq 1/2$ and $10/23\leq t\leq 5/11$.
Clearly $m\geq t$ by definition.
Our main question is the following.

\begin{question}
    What are the values of $m$ and $t$? Does $m=t$?
\end{question}

\paragraph{Acknowledgements.}
The project was initiated at the LSE Staycation workshop in September 2025.
We thank Leo Versteegen for suggesting the problem, and for hosting the workshop.

\paragraph{AI declaration.}
$T_{15}$ was found by hand.
$T_{23}$ and $T_{31}$ were found using a Python solver built with the assistance of Claude.
The main ideas of the proofs are human.
AI was used to ensure there were no missing cases, and to assist with the final write-up.

\printbibliography
\end{document}